\documentclass[reqno, 11pt, letterpaper]{amsart}

\usepackage{amsmath}
\usepackage{amssymb}
\usepackage{graphicx}
\usepackage{amsthm,graphicx,color}
\usepackage{hyperref}

\usepackage[shortlabels]{enumitem}

\newtheorem{theorem}{Theorem}

\newtheorem{proposition}[theorem]{Proposition}
\newtheorem{lemma}[theorem]{Lemma}

\theoremstyle{remark}
\newtheorem{remark}[theorem]{Remark}

\newcommand{\eps}{\varepsilon}
\newcommand{\Ent}{\operatorname{Ent}}
\newcommand{\Var}{\operatorname{Var}}
\newcommand{\diam}{\operatorname{diam}}
\newcommand{\dd}{\,dx}
\newcommand{\Sph}{\mathbb S}
\newcommand{\norm}[1]{\left\|#1\right\|}

\newcommand{\R}{\mathbb{R}}

\newcommand{\al}{\alpha}

\def\norm#1{\left\|#1\right\|}

\usepackage{wrapfig}
\usepackage{tikz}
\usetikzlibrary{arrows,calc,decorations.pathreplacing}
\definecolor{light-gray1}{gray}{0.90}
\definecolor{light-gray2}{gray}{0.80}
\definecolor{light-gray3}{gray}{0.60}

\numberwithin{equation}{section}

\numberwithin{theorem}{section}

\numberwithin{table}{section}

\numberwithin{figure}{section}

\ifx\pdfoutput\undefined
  \DeclareGraphicsExtensions{.pstex, .eps}
\else
  \ifx\pdfoutput\relax
    \DeclareGraphicsExtensions{.pstex, .eps}
  \else
    \ifnum\pdfoutput>0
      \DeclareGraphicsExtensions{.pdf}
    \else
      \DeclareGraphicsExtensions{.pstex, .eps}
    \fi
  \fi
\fi

\title[Uniqueness and stability for logarithmic Sobolev inequality]
{Uniqueness and stability for the logarithmic Sobolev inequality
on bounded convex domains}

\author[E. Jeon]{Eunchan Jeon}
\address{Institute for Industrial and Applied Mathematics, Chungbuk National University, 1, Chungdae-ro, Seowon-gu, Cheongju-si, Chungcheongbuk-do 28644, Republic of Korea}
\email{wjsdmscks2022@gmail.com; jec2026@chungbuk.ac.kr}
\author[J. Seo]{Juneyoung Seo}
\address{Innovation Center for Atomic Science, DAU G-LAMP Project Group,
Dong-A University, Busan 49315, Republic of Korea}
\email{juneys@dau.ac.kr}

\begin{document}
\begin{abstract}
Let $\Omega$ be a bounded convex domain in $\mathbb{R}^N$ for $N\geq 2$ with no regularity assumption on the boundary. On the set $\{v\in H_0^1(\Omega):\int_{\Omega} v^2\;dx=1\}$, we prove that
the functional $F(v)=\int_\Omega|\nabla v|^2-v^2\log v^2\;dx$ has exactly two minimizers $\pm\phi$ with $\phi>0$,  and establish a stability estimate: the deficit controls the squared $L^2$ distance to $\{\phi,-\phi\}$. For a suitable positive constant $c$, $c\phi$ is a weak solution of the Dirichlet problem $-\Delta u=u\log u^2$. Gallo, Mosconi and Squassina constructed a log-concave positive weak solution, which coincides with $c\phi$. In fact, we show that it is the unique positive weak solution and that is nondegenerate. We establish these results by improving the known log-concavity of this solution to the uniform bound $-D^2\log\phi\ge\kappa_{d} I$ in $\Omega$ for some
constant $\kappa_{d}>1$ depending only on $d=\operatorname{diam}(\Omega)$. This estimate allows a comparison with any positive weak solution and gives the stability result. Finally, on annuli with sufficiently large inner radius, we show that every positive extremal is nonradial, and
thus domain convexity cannot be removed.
\end{abstract}

\maketitle

\section{Introduction}\label{sec:intro}
Let $\Omega$ be a bounded domain in $\R^N$ for $N\ge2$ and denote by $\norm\cdot_2$ the $L^2(\Omega)$ norm.
We are concerned with the logarithmic Sobolev inequality
\begin{equation}\label{eq:LSI-Omega}
 \int_\Omega v^2\log v^2\dd\le\norm{\nabla v}_2^2-c_\Omega,
 \qquad v\in H_0^1(\Omega),\quad\norm v_2=1,
\end{equation}
where $c_\Omega$ is the optimal constant. By the direct method
and the strong maximum principle, there exists a positive
extremal. When $\Omega$ is convex, we prove that the positive extremal is unique and that the inequality~\eqref{eq:LSI-Omega} has a remainder term involving the square of the $L^2$ distance from the set of extremals.

By a scaling, the extremals correspond to the
least energy solutions of the following minimization problem:
\begin{align*}
    \inf\{J(v): v\in H^{1}_{0}(\Omega), F(v)=0\},
\end{align*}
where
\begin{equation}\label{eq:J}
 F(v)=\norm{\nabla v}_2^2-\int_\Omega v^2\log v^2\dd,\qquad
 J(v)=\frac12\bigl(F(v)+\norm v_2^2\bigr).
\end{equation}
On the set $\{v\in H_0^1(\Omega):\norm v_2=1\}$, any critical
point $v$ of $F$ satisfies $-\Delta v=v\log v^2+\mu v$ for
some constant $\mu\in\R$: multiplying the equation by $v$ and
integrating over $\Omega$ gives $\mu=F(v)$, and hence the scaled
function $u=e^{F(v)/2}v$ is a solution of
\begin{equation}\label{eq:pde}
 -\Delta u=u\log u^2\quad\text{in }\Omega,\qquad
 u=0\quad\text{on }\partial\Omega.
\end{equation}
Conversely, if $u\in H_0^1(\Omega)$ is a nontrivial weak solution
of~\eqref{eq:pde}:
\begin{align}\label{eq:weakpde}
    \int_{\Omega} \nabla u \cdot\nabla \xi -(\log u^{2})u\xi dx=0 \text{ for all } \xi \in H^{1}_{0}(\Omega),
\end{align}
then multiplying~\eqref{eq:pde} by $u$ and
integrating over $\Omega$ gives $F(u)=0$, so that $u/\norm u_2$ is a
critical point of $F$ under the constraint $\norm v_2=1$. 
Note that \eqref{eq:pde} is also called the stationary logarithmic Schr\"odinger equation, and it was considered 
in the physics literature~\cite{BBM}.

The critical points of $J$ in $H_0^1(\Omega)$ are the weak solutions
of~\eqref{eq:pde}. A nontrivial weak solution of~\eqref{eq:pde} is
called a \emph{least energy solution} if it attains the minimum of $J$
in the set of all nontrivial weak solutions, and for any nontrivial weak
solution $u$ of~\eqref{eq:pde} we have
\begin{equation}\label{eq:energy-intro}
 J(u)=\frac12\norm u_2^2=\frac12\exp F(u/\norm u_2).
\end{equation}
By Proposition~\ref{prop:existence}, under the map
$v\mapsto e^{c_\Omega/2}v$, a function $v\in H_0^1(\Omega)$ is an
extremal of~\eqref{eq:LSI-Omega} if and only if $e^{c_\Omega/2}v$ is a
least energy solution of~\eqref{eq:pde}.

Uniqueness of the positive extremal alone does not rule out positive
critical points of $F$ at higher energy. When $\Omega$ is convex, must
every positive critical point of $F$ on the $L^2$ unit sphere attain the minimum $c_\Omega$?

On any bounded domain in $\R^N$ that is convex, Gallo, Mosconi and
Squassina \cite{GMS} obtained a positive solution $U$
of~\eqref{eq:pde} as a limit of solutions of Lane--Emden equations when
the exponent tends to $1$, and proved that $U$ is log-concave in $\Omega$. However, it
remains open whether $U$ is a least energy solution and whether there
exists another positive solution of~\eqref{eq:pde}.

We prove that $U$ has least energy and is the unique positive weak
solution of~\eqref{eq:pde}. In particular, the positive extremal is
the only positive critical point of $F$ under the constraint $\norm v_2=1$.

\begin{theorem}\label{thm:main}
Let $\Omega$ be a bounded domain in $\R^N$ that is convex and $N\ge2$.
Then~\eqref{eq:pde} has a unique positive weak solution $U$ and
$U$ is log-concave in $\Omega$; moreover, the least energy solutions
of~\eqref{eq:pde} are $\pm U$ and the extremals of~\eqref{eq:LSI-Omega}
are $\pm U/\norm U_2$.
\end{theorem}

For any $b\ge0$, let $\Lambda_d(b)$ be the
first eigenvalue of the harmonic oscillator $-\partial_x^2+bx^2$ on the interval $(-d/2,d/2)$ with the
Dirichlet boundary condition. We will see in Lemma~\ref{lem:oscillator} that the
equation $\Lambda_d(b)=b$ has a unique solution $b=\kappa_d>1$.

\begin{theorem}\label{thm:quant-intro}
Let $\Omega$ be a bounded domain in $\R^N$ that is convex and $N\ge2$,
and let $U$ be the solution in Theorem~\ref{thm:main}, with
$d=\diam\Omega$ and $\phi=U/\norm U_2$. Then the following hold.
\begin{enumerate}
\item $-D^2\log U\ge\kappa_d I$ in $\Omega$.
\item For any function $v\in H_0^1(\Omega)$ satisfying $\norm v_2=1$,
\begin{equation}\label{eq:stability-intro}
 \delta (v):=F(v)-c_\Omega\ge(\kappa_d-1)\min_{\sigma=\pm1}\norm{v-\sigma\phi}_2^2.
\end{equation}
\item Let $L_+$ be the self-adjoint operator
associated with the closed quadratic form
\begin{equation}\label{eq:q}
 q_+(h)=\norm{\nabla h}_2^2-\int_\Omega h^2\log U^2\dd-2\norm h_2^2,\qquad
 \mathcal D(q_+)=H_0^1(\Omega).
\end{equation}
The unique negative eigenvalue of $L_+$ is $-2$, which is simple, the
kernel of $L_+$ is $\{0\}$, and
$q_+(h)\ge2(\kappa_d-1)\norm h_2^2$ holds for any function
$h\in H_0^1(\Omega)$ that is orthogonal to $U$ in $L^2(\Omega)$.
\end{enumerate}
\end{theorem}
\begin{remark}
(i) By Lemma~\ref{lem:oscillator}, $\kappa_{d}-1=O(e^{-cd^{2}})$, so the constant in \eqref{eq:stability-intro} degenerates at a Gaussian rate as $d=\diam(\Omega)\to \infty$. This is consistent with the known stability results of the logarithmic Sobolev inequality (LSI) on $\R^{N}$ (see \cite{BGRS, BDS, C91, DEFFL, FIL, IK}). By translation invariance, the extremals of LSI on $\R^{N}$ form the non-compact family of translates and multiples of the Gausson $\mathcal{G}(x)=e^{(N-|x|^{2})/2}$, so no stability estimates with respect to distance to a single pair can hold there; boundedness of $\Omega$ breaks the translation invariance, and this is what makes \eqref{eq:stability-intro} possible. Moreover, since $\kappa_{d}$ depends only on $d=\diam(\Omega)$, \eqref{eq:stability-intro} holds in particular for balls of radius $d/2$, which exhaust $\R^{N}$ as $d\to\infty$. Hence, the constant in \eqref{eq:stability-intro} must vanish in this limit.

    (ii)  In \cite[Corollary~1.2]{DEFFL}, the deficit of the Gaussian LSI is bounded below by the squared $L^{2}(w^{2}dx)$ distance for $w=\mathcal{G}/\|\mathcal{G}\|_{L^{2}(\R^{N})}$, to the family $\{ce^{b\cdot x}\}_{c\in \R,b\in \R^{N}}$ with a dimension-free constant. By $u\mapsto wu$, this is the squared $L^{2}(dx)$ distance to the translates and multiples of $\mathcal{G}$, which reflects the translation invariance of $\R^{N}$. Thus, \eqref{eq:stability-intro} is the bounded domain counterpart of \cite{DEFFL} with the same norm and same exponent.
\end{remark}
When $\Omega$ is not convex, the uniqueness of the positive extremal
does not hold in general.

\begin{theorem}\label{thm:annulus}
Let $N\ge2$ and $A=\{x\in\R^N:R<|x|<R'\}$, with $0<R<R'$ and
$R^2\ge(N-1)/2$. Positive extremals of~\eqref{eq:LSI-Omega} on $A$ are nonradial, and thus not unique.
\end{theorem}

\begin{remark}[{\em Comparison with \cite{JSY}}]
After this work was completed, we learned of the preprint \cite{JSY} (posted December 25, 2026), where positive solutions of \eqref{eq:pde} are classified on convex domains with locally $C^{2,\al}$ boundary. When $\Omega$ is bounded, they proved the uniqueness and the nondegeneracy. On bounded domains the two approaches differ in the following respects.

(i) We assume no regularity of $\partial\Omega$. We remove the boundary regularity assumption required for the boundary behavior of the quotient of two positive solutions by considering an exhaustion argument (see the Idea of proofs below).

(ii) The curvature bound of \cite{JSY}, $-D^{2}\log U>I$ is obtained from a maximum principle at an interior minimum of the smallest eigenvalue, which requires the boundary blow-up of $-D^{2}\log U$; ours $-D^{2}\log U\geq \kappa_{d}I$ depends only on $d=\text{diam}(\Omega)$, and uses no information at the boundary.

(iii) The gap $\kappa_{d}-1$ yields the stability inequality \eqref{eq:stability-intro} and the spectral gap in Theorem~\ref{thm:quant-intro}(3), which have no counterpart in \cite{JSY}; the symmetry breaking of Theorem~\ref{thm:annulus} is also not considered there. Unbounded domains and the case $N=1$, treated in \cite{JSY}, are outside the scope of this paper.
\end{remark}
\subsection*{Related results}
In $\R^N$, the Euclidean form of the inequality of Gross~\cite{Gross}
has the sharp constant $N(1+\frac12\log\pi)$, which is attained by
$\mathcal{G}/\| \mathcal{G}\|_{L^{2}(\R^{N})}$ for $\mathcal{G}(x)=e^{(N-|x|^2)/2}$, and for the variational
problem in $\R^N$ and its relation to power nonlinearities we refer
to~\cite{Caz,DMS,WZ}. For positive radial solutions vanishing at infinity, 
the uniqueness result of Troy~\cite{Troy} applies up to a scaling for $1\le N\le9$, and for
$N\ge3$ any positive solution in $C^2(\R^N)$ that converges to zero at
infinity is a translation of $\mathcal{G}$~\cite{DMS}.

The question whether any positive solution is a least energy solution
also arises for the Lane--Emden equation $-\Delta u=u^p$ ($p>1$) with
the Dirichlet boundary condition $u=0$ on $\partial\Omega$. On smooth
bounded domains in two dimensions that are convex, Lin~\cite{Lin} proved
the uniqueness of least energy solutions, and De Marchis, Grossi, Ianni
and Pacella \cite[Theorem~1.4]{DGIP} proved the uniqueness of positive
solutions when $p$ is sufficiently large; in the logarithmic problem, we
pass from the minimizers to any positive solution by a comparison with
first eigenfunctions under the Dirichlet boundary condition. 
More recently, Chen, Luo, Peng, Zhong and Zhou~\cite{CLPZZ} proved uniqueness of positive solutions for every $p>1$ on smooth bounded convex domain $\Omega\subset \R^{2}$, and  
Bartolucci, Cosentino, Dutta and Thizy~\cite{BCDT} removed the regularity assumption for $\partial\Omega$.

\subsection*{Idea of the proofs}
Let $U$ be the log-concave positive solution in~\cite{GMS}, and set
$\phi=U/\norm U_2$ and $d\mu=\phi^2\dd$. For any function
$v\in C_c^\infty(\Omega)$ satisfying $\norm v_2=1$, with $g=v/\phi$, the
ground state representation of $F$ gives
\[
 F(v)-F(\phi)=\int_\Omega |\nabla g|^2\,d\mu
                  -\int_\Omega g^2\log g^2\,d\mu .
\]
To obtain the stability inequality, we bound the second term on the
right-hand side from above by $c\int_\Omega|\nabla g|^2\,d\mu$ for some
constant $c<1$.

Set $V_U=-\log U^2$, and take a sequence of smooth domains $G_j$ that
are uniformly convex with $\overline{G_j}\subset G_{j+1}\subset\Omega$
and $\bigcup_j G_j=\Omega$, so that the positive normalized first
eigenfunctions $p_j$ of $-\Delta+V_U$ on $G_j$ with the Dirichlet
boundary condition converge to $\phi$ on any compact subset of $\Omega$.
Let $a\ge0$ be the infimum of the eigenvalues of $-D^2\log U$ in
$\Omega$. Since $D^2V_U\ge2aI$, the comparison theorem of Andrews and
Clutterbuck~\cite{AC} with the potential $ax^2$ implies that
$-D^2\log p_j\ge\Lambda_d(a)I$ in $G_j$, and passing to the limit as
$j\to\infty$ gives $a\ge\Lambda_d(a)$ and hence $a\ge\kappa_d>1$. We
also need this bound before passing to the limit: since $\Lambda_d$ is
monotone increasing, we have $-D^2\log p_j\ge\kappa_d I$ in $G_j$ for
every $j$.

From $-D^2\log\phi^2\ge2\kappa_d I$ we obtain $c=1/\kappa_d<1$ in the
weighted logarithmic Sobolev inequality~\cite{BE,BL}, which allows us to
extend the ground state representation from $C_c^\infty(\Omega)$ to
$H_0^1(\Omega)$ (Proposition~\ref{prop:absorption}). By the weighted
Poincar\'e inequality, $(1-1/\kappa_d)\int_\Omega|\nabla g|^2\,d\mu$ is
bounded from below by a positive constant times
$1-\langle v,\phi\rangle^2$, so that $\pm\phi$ are the unique minimizers
of $F$ and~\eqref{eq:stability-intro} holds. The weighted Poincar\'e
inequality also bounds $q_+$ from below on $U^\perp$.

To show that there is no positive critical point whose energy is larger
than $c_\Omega$, let $\psi$ be any positive solution of~\eqref{eq:pde}
and let $s_j$ be the positive normalized first eigenfunction of
$-\Delta+V_\psi$ on $G_j$, where $V_\psi=-\log\psi^2$. Instead of
proving boundary estimates for $\psi/U$ on $\partial\Omega$, we consider
$s_j/p_j$, which extends to a smooth positive function on
$\overline{G_j}$: in the Bochner identity for $\log(s_j/p_j)$, when we
pass from the operator with $p_j$ to that with $s_j$, the coefficient of
the extra gradient term is equal to zero and the weight $s_j^2$ makes
the boundary integral on $\partial G_j$ equal to zero. From
$V_\psi-V_U=-2\log(\psi/U)$ and the ground state representation we
obtain
\[
 (\kappa_d-1)\norm{s_j\nabla\log(s_j/p_j)}_{L^2(G_j)}
 \le\sqrt{\lambda_j}+\sqrt{\nu_j},
\]
where $\lambda_j$ and $\nu_j$ are the first eigenvalues on $G_j$ for
$V_U$ and $V_\psi$, respectively, and both converge to zero as
$j\to\infty$. Thus the quadratic form for $-\Delta+V_U$ at $s_j$
converges to zero, and by compactness $s_j\to\phi$ in $L^2(\Omega)$. Then, by the Fatou lemma, we can conclude that $\nabla \log(\psi/U)=0$, and thus $\psi=U$ by~\eqref{eq:pde}.
\subsection*{Notation}
\begin{enumerate}
    \item For domain $D$ and $D'\subset D$, $D'\Subset D$ when $\overline{D'}$ is compact and  $\overline{D'}\subset D$.
    \item For $S\subset \R^{N}$, $|S|$ is the $N$-dimensional Lebesgue measure of $S$, and $1_{S}$ is the characteristic function of $S$.
    \item $\|v\|_{H^{1}}^{2}:=\|\nabla v\|_{2}^{2}+\|v\|_{2}^{2}$.
    \item A positive function $v$ is {\em log-concave} when $-\log v$ is convex.  $D^{2}v$ is the Hessian of $v$.
    \item Let $k\in \mathbb{N}\setminus\{0\}$. For symmetric $k\times k$ matrix $A$ and  $b\in \R$, $A\geq bI$ means $x\cdot Ax\geq b|x|^{2}$ for all $x\in \R^{k}$.
\end{enumerate}

\section{Preliminaries}\label{sec:prelim}
Unspecified integrals are over $\Omega$. For functions on $G$ or $G_j$,
we write $\norm\cdot_p$ for the $L^p$ norm on that set.
We use $\langle\cdot,\cdot\rangle$ for the $L^2$ inner product
or the duality pairing between $H^{-1}$ and $H_0^1$.
The proofs of the five lemmas are in the appendix.

Comparison with the interval problem improves a curvature bound
$a$ to $\Lambda_d(a)$ whenever $a<\kappa_d$. The following criterion
will be used for the infimum of the directional curvatures.

\begin{lemma}\label{lem:oscillator}
Let $d>0$. The ratio $\Lambda_d(b)/b$ is continuous and decreases
strictly from $\infty$ to $0$ as $b$ ranges over $(0,\infty)$.
Since $\Lambda_d(1)>1$, the unique fixed point $\kappa_d$ of
$\Lambda_d$ satisfies $\kappa_d>1$. In particular,
\begin{equation}\label{eq:root-sign}
 a\ge\Lambda_d(a)\quad\Longleftrightarrow\quad a\ge\kappa_d
 \qquad(a\ge0).
\end{equation}
Moreover, $\kappa_{d}-1=O(e^{-cd^{2}})$ for some $c>0$ independent of $d$ as $d\to \infty$.
\end{lemma}
\begin{proof}
    See Appendix \ref{Pflem:oscillator}.
\end{proof}

Since $t\log t^2$ is not Lipschitz at zero, we record the positivity
result needed for nonnegative minimizers.
\begin{lemma}\label{lem:regularity}
Let $G\subset\R^N$, $N\ge2$, be a bounded connected open set.
Every weak solution of $-\Delta u=u\log u^2$ in $H_0^1(G)$
belongs to $C^{1,\alpha}_{\rm loc}(G)$ for every $0<\alpha<1$. Every
nonzero nonnegative weak solution is positive in $G$ and belongs to
$C^\infty(G)$.
\end{lemma}
\begin{proof}
    See Appendix \ref{Pflem:regularity}.
\end{proof}

For the ground-state transform we use the notation
\[
 V_w=-\log w^2,\qquad T_wh=\nabla h-h\nabla\log w .
\]

\begin{lemma}\label{lem:groundstate}
Let $w$ be a positive weak solution of \eqref{eq:pde}. Then $w$ is
smooth in $\Omega$ and, for every domain $D\Subset\Omega$,
\begin{equation}\label{eq:compact-transform}
 Q_{w,D}(h):=\int_D(|\nabla h|^2+V_wh^2)\dd
 =\norm{T_wh}_{L^2(D)}^2\qquad(h\in H_0^1(D)).
\end{equation}
If $\Omega$ is convex and $\log w$ is concave, then $w$ is
bounded and $V_w$ is bounded below on $\Omega$.
\end{lemma}
\begin{proof}
    See Appendix \ref{Pflem:groundstate}.
\end{proof}

We approximate the domain from within, keeping the potential fixed.
The exhaustion is independent of the solution.

\begin{lemma}\label{lem:exhaustion}
Let $\Omega$ be a bounded convex domain. There are smooth uniformly
convex domains $G_j\Subset G_{j+1}\Subset\Omega$ with
$\bigcup_jG_j=\Omega$ for which the following assertions hold.
\begin{enumerate}
\item For each positive weak solution $w$ of \eqref{eq:pde}, write
$Q_{w,j}=Q_{w,G_j}$ and let $\lambda_{w,j}$ be the first Dirichlet
eigenvalue of $-\Delta+V_w$ on $G_j$. Then $\lambda_{w,j}\downarrow0$.

\item If $U$ is a positive log-concave weak solution, every sequence of
nonnegative functions $r_j\in H_0^1(G_j)$ with $\norm{r_j}_2=1$
and $Q_{U,j}(r_j)\to0$ converges after extension by zero to
$\phi=U/\norm U_2$ in $L^2(\Omega)$. Moreover, for the positive
$L^2$-normalized first eigenfunctions $p_j$ for $-\Delta+ V_U$ on $H^{1}_{0}(G_{j})$, $p_{j}\to \phi$ in $C^2_{\rm loc}(\Omega)$.
\end{enumerate}
\end{lemma}
\begin{proof}
    See Appendix \ref{Pflem:exhaustion}.
\end{proof}

On a bounded open set $G$, let $F_G$ and $J_G$ denote the
functionals in \eqref{eq:J} with $G$ in place of $\Omega$.

\begin{lemma}\label{lem:functionals}
Let $G\subset\R^N$ be a bounded open set.
\begin{enumerate}
\item $F_G$ and $J_G$ are of class $C^1$ on $H_0^1(G)$.
The map $v\mapsto\int_G v^2\log v^2\dd$ is continuous on $L^s(G)$
for each $2<s<\infty$.
\item A function $v\in H_0^1(G)$ solves \eqref{eq:pde} weakly on $G$
if and only if $J_G'(v)=0$. For every $v\in H_0^1(G)$,
$\langle J_G'(v),v\rangle=F_G(v)$.
\item For $v\in H_0^1(G)\setminus\{0\}$ and $t>0$,
\[
 F_G(tv)=t^2\bigl(F_G(v)-\norm v_2^2\log t^2\bigr).
\]
\item If $\norm v_2=1$, then
$J_G(tv)=\tfrac12t^2(F_G(v)+1-\log t^2)$ for $t>0$.
The unique positive zero of $t\mapsto F_G(tv)$ is $t=e^{F_G(v)/2}$,
at which $J_G(tv)=\tfrac12 e^{F_G(v)}$.
For every $w\ne0$ satisfying $F_G(w)=0$, in particular every
nonzero weak solution,
\begin{equation}\label{eq:Nehari}
 F_G(w/\norm w_{L^2(G)})=\log\norm w_{L^2(G)}^2,\qquad
 J_G(w)=\frac12\norm w_{L^2(G)}^2.
\end{equation}
\end{enumerate}
\end{lemma}
\begin{proof}
    See Appendix \ref{Pflem:functionals}.
\end{proof}

Each ray $\{tv:t>0\}$ with $v\ne0$ meets the \emph{Nehari set}
$\{w\in H_0^1(G)\setminus\{0\}:F_G(w)=0\}$ at the unique maximum
of $t\mapsto J_G(tv)$.

\begin{proposition}\label{prop:existence}
Let $G\subset\R^N$, $N\ge2$, be a bounded connected open set.
The infimum
\[
 c_G=\inf\{F_G(v):v\in H_0^1(G),\ \norm v_2=1\}
\]
is attained by a nonnegative function. Every minimizer $\phi$ satisfies
\begin{equation}\label{eq:EL}
 -\Delta\phi=\phi\log\phi^2+c_G\phi\quad\text{in }G.
\end{equation}
The function $u=e^{c_G/2}\phi$ is a least energy solution on $G$
with $J_G(u)=\tfrac12e^{c_G}$, and $u>0$ if $\phi\ge0$.
Conversely, normalizing any least energy solution gives a minimizer.
\end{proposition}

\begin{proof}
Fix a subcritical exponent $p>2$. For $v\in H_0^1(G)$ with
$\norm v_{L^{2}(G)}=1$, apply Jensen's inequality to the probability measure
$v^2\dd$ and then the Sobolev inequality to obtain
\begin{align*}
     \int_Gv^2\log v^2\dd&=\frac{2}{p-2}\int_Gv^2\log |v|^{p-2}\dd
 \\&\le\frac2{p-2}\log\|v\|_{L^{p}(G)}^{p}
 \le C(1+\log(1+\norm{\nabla v}_{L^{2}(G)}^2))
\end{align*}
with $C$ independent of $v$. Hence $F_G$ is coercive on the unit
sphere $\{v\in H^{1}_{0}(G):\|v\|_{L^{2}(G)}=1\}$. A minimizing sequence has a subsequence converging weakly
in $H_0^1(G)$ and strongly in $L^p(G)$. The limit has unit $L^2$
norm and minimizes $F_G$ by Lemma~\ref{lem:functionals}(1) and weak
lower semicontinuity of the Dirichlet integral. Since $F_{G}(v)=F_{G}(|v|)$ and $\|v\|_{L^{2}(G)}=\||v|\|_{L^{2}(G)}$ for all $v\in H^{1}_{0}(G)$, there exists a nonnegative minimizer.

Now let $\phi$ be any minimizer. Since $F_G$ is $C^1$, the Lagrange
multiplier rule gives
\begin{equation}\label{eq:EL2}
 -\Delta\phi=\phi\log\phi^2+\lambda\phi\quad\text{in }G,
\end{equation}
for some $\lambda\in\R$. Testing with $\phi$ identifies
$\lambda=F_G(\phi)=c_G$. Rescaling as in the introduction, we obtain
a weak solution $u=e^{c_G/2}\phi$. If $\phi\ge0$,
Lemma~\ref{lem:regularity} yields $u>0$ in $G$.

To compare energies, take any nonzero weak solution $w$.
By \eqref{eq:Nehari},
\[
 J_G(w)=\frac12\exp F_G(w/\norm w_{L^{2}(G)})\ge\frac12e^{c_G},
\]
and $e^{c_G/2}\phi$ attains this value. Hence it is a least energy
solution, and the normalization of every least energy solution minimizes
$F_G$ on the unit sphere.
\end{proof}
We need weighted inequalities for the quotient of a Sobolev function
by a positive solution, even when the quotient is unbounded near the
boundary. For a probability measure $\mu$ on $\Omega$, we consider
\[
 \Ent_\mu(g^2)=\int g^2\log g^2\,d\mu
 -\Big(\int g^2\,d\mu\Big)\log\Big(\int g^2\,d\mu\Big),\qquad
 \Var_\mu(g)=\int g^2\,d\mu-\Big(\int g\,d\mu\Big)^2,
\]
where $0\log0=0$. If $d\mu=e^{-W}dx$ and $D^{2}W\geq 2mI$ for some $m>0$, then the weighted Poincar\'e inequality and logarithmic Sobolev inequality hold with constants depending only on $m$. We apply them to $d\mu=(u/\|u\|_{2})^{2}dx$, where $u$ is a positive weak solution of \eqref{eq:pde} with $-D^{2}\log u\geq mI$. Since $u$ vanishes on $\partial\Omega$, the potential $-\log u^{2}$ in unbounded near the boundary, and \eqref{eq:compact-transform} does not pass from test functions to $H^{1}_{0}(\Omega)$ trivially. However, when $m>1$, the entropy inequality compensates for this, and the following proposition summarizes our results.
\begin{proposition}\label{prop:absorption}
Let $\Omega\subset\R^N$, $N\ge2$, be a bounded convex domain, and let
$u\in H_0^1(\Omega)\cap L^\infty(\Omega)\cap C^\infty(\Omega)$ be a
positive weak solution of \eqref{eq:pde} with $-D^2\log u\ge mI$
for some $m>1$. Put $\phi=u/\norm u_2$, $d\mu=\phi^2\dd$ and
\[
 E(v)=\int\phi^2|\nabla(v/\phi)|^2\dd,
\]
initially allowing the value $+\infty$. For every $v\in H_0^1(\Omega)$,
\begin{enumerate}
\item $\int v^2|\log u^2|\dd<\infty$ and
$E(v)=\norm{\nabla v}_2^2-\int v^2\log u^2\dd$.
\item $E(v)\le C\norm v_{H^1(\Omega)}^2$ with $C$ independent of $v$.
\item $\Ent_\mu\bigl((v/\phi)^2\bigr)\le m^{-1}E(v)$ and
$\Var_\mu(v/\phi)\le(2m)^{-1}E(v)$.
\end{enumerate}
\end{proposition}
\begin{proof}
Write $d\mu=e^{-W}\dd$ with $W=-2\log\phi$. Since $D^2W\ge2mI$
on the convex set $\Omega$, we can take $c=2m$ in \cite[(3.1)]{BL}.
We use the Brascamp--Lieb inequality \cite{BrascampLieb1976} and
the logarithmic Sobolev inequality in the forms given by
Bobkov and Ledoux \cite[Propositions~2.1 and 3.1]{BL}, respectively.
For $g\in C_c^\infty(\Omega)$ these read
\[
 \Var_\mu(g)\le\frac1{2m}\int|\nabla g|^2\,d\mu,\qquad
 \Ent_\mu(g^2)\le\frac1m\int|\nabla g|^2\,d\mu.
\]
For the entropy bound we use only the case $f^2=e^h$,
$h\in C_c^\infty(\Omega)$, treated in the proof of
\cite[Proposition~3.1]{BL}. Take $h=\log(1+g^2/\delta)$ with
$\delta>0$ and use homogeneity of entropy. As $\delta\downarrow0$,
$\Ent_\mu(g^2+\delta)\to\Ent_\mu(g^2)$ by bounded convergence,
while $|\nabla\sqrt{g^2+\delta}|\le|\nabla g|$.

For nonzero $v\in C_c^\infty(\Omega)$, take $g=v/\phi$.
The potential term in the entropy identity
\begin{equation}\label{eq:entropy-identity}
 \Ent_\mu(g^2)=\int v^2\log\frac{v^2}{\norm v_2^2}\dd
       -\int v^2\log u^2\dd+\norm v_2^2\log\norm u_2^2
\end{equation}
also occurs in $E(v)=\norm{\nabla v}_2^2-\int v^2\log u^2\dd$,
by \eqref{eq:compact-transform} on an interior domain containing
the support of $v$. It cancels in $E(v)-\Ent_\mu(g^2)$.
Since $\Ent_\mu(g^2)\le m^{-1}E(v)$, we obtain
\begin{equation}\label{eq:absorb}
 (1-m^{-1})E(v)
 \le\norm{\nabla v}_2^2-\int v^2\log(v^2/\|v\|_{2}^{2})\dd-\|v\|_{2}^{2}\log\norm u_2^2.
\end{equation}
Jensen's inequality for the normalized Lebesgue measure on $\Omega$
gives $\int v^2\log(v^2/\norm v_2^2)\dd\ge-\norm v_2^2\log|\Omega|$. Hence
$E(v)\le C\norm v_{H^1}^2$ for $v\in C_c^\infty(\Omega)$, with $C$
depending only on $u$, $\Omega$ and $m$.

The potential is controlled by the same estimate. Choose $B\ge0$
so that $B-\log u^2\ge1$, using boundedness of $u$. For
$v\in C_c^\infty(\Omega)$, \eqref{eq:compact-transform} gives
\begin{equation}\label{eq:potentialbound}
 \int(B-\log u^2)v^2\dd
 =E(v)-\norm{\nabla v}_2^2+B\norm v_2^2
 \le C'\norm v_{H^1}^2.
\end{equation}
These two bounds give continuous extensions of the maps
\[
 v\longmapsto\nabla v-v\nabla\log u,
 \qquad v\longmapsto(B-\log u^2)^{1/2}v,
\]
from $C_c^\infty(\Omega)$ to $H_0^1(\Omega)$ with values in $L^2$.
Their squared $L^2$ norms on test functions are $E(v)$ and the
left side of \eqref{eq:potentialbound}, respectively. Since the
coefficients are smooth in the interior, the extensions agree
locally with the displayed expressions. In particular,
$v/\phi\in H^1_{\rm loc}(\Omega)$, $\phi\nabla(v/\phi)=\nabla v-v\nabla\log u$,
and $\int v^2|\log u^2|\dd<\infty$. Passing to the limit in the squared
norms proves (1) and (2) for every $v\in H_0^1(\Omega)$.

To extend (3), take $0\ne v\in H_0^1(\Omega)$ and choose nonzero
$v_j\in C_c^\infty(\Omega)$ converging to $v$ in $H_0^1$.
Then $g_j=v_j/\phi\to g=v/\phi$ in $L^2(\mu)$ and
$\int|\nabla(g_j-g)|^2\,d\mu=E(v_j-v)\to0$.
The variance therefore converges. For the entropy, the potential
integrals converge by the second extension above and the integrals
of $v_j^2\log v_j^2$ by Lemma~\ref{lem:functionals}(1).
Since $\phi^2g^2\log g^2=v^2\log v^2-v^2\log\phi^2$ is integrable,
\eqref{eq:entropy-identity} holds for $v$ and gives convergence of
the entropies. Both inequalities are immediate for $v=0$.
\end{proof}

\section{Uniqueness of the positive weak solution}\label{sec:positive}
In this section, we prove the uniqueness of the positive weak solution of \eqref{eq:pde}. We start by showing that the estimate for $-D^2\log u$ holds for any
log-concave positive solution of~\eqref{eq:pde}.

\begin{proposition}\label{prop:curvature}
Let $\Omega$ be a bounded domain in $\R^N$ that is convex and $N\ge2$,
with $d=\diam\Omega$. Any weak solution $u$ of~\eqref{eq:pde} that is
positive and log-concave belongs to
$L^\infty(\Omega)\cap C^\infty(\Omega)$ and satisfies
\begin{equation}\label{eq:curvature}
 -D^2\log u\ge\kappa_dI\quad\text{in }\Omega.
\end{equation}
Moreover, on the domains $G_j$ in Lemma~\ref{lem:exhaustion}, the
positive normalized first eigenfunctions $p_j$ of $-\Delta+V_u$ satisfy
$-D^2\log p_j\ge\kappa_d I$ in $G_j$ for all $j\ge 1$.
\end{proposition}
\begin{proof}
By Lemma~\ref{lem:groundstate}, $u$ is bounded and smooth in $\Omega$.
Set $V=V_u$, and let $a\ge0$ be the supremum of all constants $b$ such
that $-D^2\log u\ge bI$ in $\Omega$, so that $0\le a<\infty$ and
$D^2V\ge2aI$ in $\Omega$. Since $\Omega$ is convex, for any
$x,y\in\Omega$ with $x\neq y$ we have $(1-t)x+ty\in\Omega$ for all
$t\in[0,1]$, and for $e=(y-x)/|y-x|$ integrating with respect to
$t\in[0,1]$ gives
\[
 (\nabla V(y)-\nabla V(x))\cdot e\ge2a|y-x|,
\]
where the right-hand side is equal to $2\frac{d}{ds}(as^2)$ at
$s=|y-x|/2$. Thus $V$ satisfies the assumption of~\cite[Theorem~1.5]{AC}
with the potential $as^2$ in one dimension. Applying this theorem on each $G_j$ in
Lemma~\ref{lem:exhaustion} gives
\[
 (\nabla\log p_j(y)-\nabla\log p_j(x))\cdot e
 \le2(\log\eta_j)'(|y-x|/2)\qquad(x\neq y\in G_j),
\]
where $\eta_j$ is the positive even first eigenfunction of
$-d^2/ds^2+as^2$ with the Dirichlet boundary condition on
$(-\frac12\diam G_j,\frac12\diam G_j)$. Multiplying by $|y-x|^{-1}$ and
passing to the limit as $y\to x$ along $e$, since $\eta_j$ is even with
$-\eta_j''(0)=\Lambda_{\diam G_j}(a)\eta_j(0)$, we obtain
\[
 D^2\log p_j(x)[e,e]\le(\log\eta_j)''(0)
 =-\Lambda_{\diam G_j}(a)\le-\Lambda_d(a),
\]
where the last inequality follows from the monotonicity of the first
eigenvalue with respect to the domain, since $\diam G_j\le d$.

From Lemma~\ref{lem:exhaustion}, $p_j$ converges to $u/\norm u_2$ in
$C^2$ on any compact subset of $\Omega$, so that
$-D^2\log u\ge\Lambda_d(a)I$ in $\Omega$. By the definition of $a$ we
get $a\ge\Lambda_d(a)$, and hence $a\ge\kappa_d$
by~\eqref{eq:root-sign}. This proves~\eqref{eq:curvature}.

For every $j$ we have shown that $-D^2\log p_j\ge\Lambda_d(a)I$ in
$G_j$, and since $\Lambda_d$ is monotone increasing by the Rayleigh
principle, we have $\Lambda_d(a)\ge\Lambda_d(\kappa_d)=\kappa_d$.
\end{proof}

Next, we estimate $F(v)-F(\phi)$ without assuming that $\phi$ is a
minimizer of $F$.

\begin{proposition}\label{prop:quantitative}
Let $u$ be a positive weak solution of~\eqref{eq:pde} that is
log-concave on a bounded convex domain $\Omega$ in $\R^N$ of diameter $d$. 
Set $\phi=u/\norm u_2$ and let $E$ be defined as in
Proposition~\ref{prop:absorption}. For any function
$v\in H_0^1(\Omega)$ satisfying $\norm v_2=1$,
\[
 F(v)-F(\phi)\ge(1-\kappa_d^{-1})E(v)
 \ge 2(\kappa_d-1)\bigl(1-\langle v,\phi\rangle^2\bigr).
\]
In particular,
\[
 F(v)-F(\phi)\ge(\kappa_d-1)\min_{\sigma=\pm1}\norm{v-\sigma\phi}_2^2.
\]
\end{proposition}

\begin{proof}
From Proposition~\ref{prop:curvature}, Proposition~\ref{prop:absorption}
applies with $m=\kappa_d>1$. Set $d\mu=\phi^2\dd$ and $g=v/\phi$. As
$F(\phi)=\log\norm u_2^2$ by~\eqref{eq:Nehari}, it follows
from~\eqref{eq:entropy-identity}, the ground state representation of $F$
and $\Ent_\mu\bigl((v/\phi)^2\bigr)\le\kappa_d^{-1}E(v)$ that
\begin{equation}\label{eq:exactdeficit}
 F(v)-F(\phi)=E(v)-\Ent_\mu\bigl((v/\phi)^2\bigr)
 \ge(1-\kappa_d^{-1})E(v).
\end{equation}
Since $\int_\Omega g\,d\mu=\langle v,\phi\rangle$ and
$\int_\Omega g^2\,d\mu=1$, from the weighted Poincar\'e inequality we
obtain
\[
 1-(\langle v,\phi\rangle)^2=\Var_\mu(g)\le (2\kappa_{d})^{-1}E(v).
\]
If we choose $\sigma\in\{\pm1\}$ such that
$\langle v,\sigma\phi\rangle=|\langle v,\phi\rangle|$, then we have
\[
 \min_{\sigma=\pm1}\norm{v-\sigma\phi}_2^2
 =2(1-|\langle v,\phi\rangle|)\le 2(1-(\langle v,\phi\rangle)^2). \qedhere
\]
\end{proof}

\begin{proof}[Proof of Theorem~\ref{thm:main} (Uniqueness of the least energy solution)]
By
\cite[Theorem 1.1 and its construction]{GMS}, there exists a positive log-concave solution $U$ of \eqref{eq:pde}.
Put $\phi=U/\norm U_2$. Since $\kappa_d>1$,
Proposition~\ref{prop:quantitative} shows that $\pm\phi$ are the unique
minimizers of $F$ in $\{v\in H_0^1(\Omega):\norm v_2=1\}$, so that
$c_\Omega=F(\phi)=\log\norm U_2^2$ by~\eqref{eq:Nehari}, and by
Proposition~\ref{prop:existence} the least energy solutions
of~\eqref{eq:pde} are $\pm e^{c_\Omega/2}\phi=\pm U$. Since the same
result holds for any log-concave positive solution of~\eqref{eq:pde},
$U$ is the unique solution in this class. In particular, $U$ is log-concave.
\end{proof}
Now we exploit the inequality $\kappa_d>1$ again to show that any positive weak
solution $\psi$ of~\eqref{eq:pde}
equal to $U$. Note that only the solution $U$ is assumed to be
log-concave.

\begin{proof}[Completion of the proof of Theorem~\ref{thm:main}]
Let $\psi$ be any positive weak solution of~\eqref{eq:pde} in
$\Omega$, and set $q=\log(\psi/U)$. On the domain $G_j$ in
Lemma~\ref{lem:exhaustion}, let $p_j$ be the first eigenfunction of
$-\Delta+V_U$ with $p_j>0$ and $\norm{p_j}_{L^2(G_j)}=1$, let $s_j$ be
the first eigenfunction of $-\Delta+V_\psi$ with $s_j>0$ and
$\norm{s_j}_{L^2(G_j)}=1$, and set
\[
 \lambda_j=\lambda_{U,j},\qquad \nu_j=\lambda_{\psi,j},\qquad
 q_j=\log(s_j/p_j),\qquad K_j=-D^2\log p_j .
\]
By Proposition~\ref{prop:curvature}, we see that $K_j\ge\kappa_d I$ in
$G_j$. For all $j\ge1$, the functions $p_j$ and $s_j$ are in
$C^\infty(\overline{G_j})$ and satisfy the inequality
$(\Delta-M_j)f\le0$ in $G_j$ for some constant $M_j\ge0$ sufficiently
large; by the strong maximum principle and Hopf's lemma, we see that
$\partial p_j/\partial\nu>0$ and $\partial s_j/\partial\nu>0$ on
$\partial G_j$, where $\nu$ is the unit inner normal of $\partial G_j$. Then $s_{j}/p_{j}$ is positive and  $q_{j}\in C^\infty(\overline{G_j})$.

Define the operator $\mathcal{L}_f=\Delta+2\nabla\log f\cdot\nabla$. From the
equations for $p_j$ and $s_j$
\[(-\Delta+V_{U})p_{j}=\lambda_{j}p_{j} \text{ and } (-\Delta+V_{\psi})s_{j}=\nu_{j}s_{j} \text{ in } G_{j},\]
we obtain that
\[\Delta\log p_{j}=V_{U}-\lambda_{j}-|\nabla \log p_{j}|^{2} \text{ and } \Delta\log s_{j}=V_{\psi}-\nu_{j}-|\nabla \log s_{j}|^{2} \text{ in } G_{j}, \]
and thus
\[
 \mathcal{L}_{p_j}q_j=-|\nabla q_j|^2-2q+\lambda_j-\nu_j ,
\]
where $-2q=V_\psi-V_U$. Note that Bochner's formula for $\mathcal{L}_{f}$ and smooth $\xi,f\in C^{\infty}(\overline{G_{j}})$ with $f>0$ on $G_{j}$,
\begin{align}\label{dilLBochner}
    \frac{1}{2}\mathcal{L}_{f}(|\nabla \xi|^{2})=|D^{2}\xi|^{2}+\nabla \xi\cdot\nabla (\mathcal{L}_{f}\xi)+2D^{2}(-\log f)[\nabla \xi,\nabla\xi] \text{ in } G_{j}.
\end{align}
Then, by applying \eqref{dilLBochner} for $f=p_{j}$ and $\xi=q_{j}$, we derive
\begin{align*}
     \frac{1}{2}\mathcal{L}_{p_j}(|\nabla q_j|^2)
 &=|D^2q_j|^2+2K_j[\nabla q_j,\nabla q_j]+\nabla q_{j}\cdot \nabla(\mathcal{L}_{p_{j}}q_{j})\\&=|D^2q_j|^2+2K_j[\nabla q_j,\nabla q_j]-\nabla q_{j}\cdot\nabla(|\nabla q_{j}|^{2})-2\nabla q_{j}\cdot \nabla q.
\end{align*}
Since $\mathcal{L}_{s_j}=\mathcal{L}_{p_j}+2\nabla q_j\cdot\nabla$, passing to
$\mathcal{L}_{s_j}$ cancels the term $-\nabla q_j\cdot\nabla (|\nabla q_j|^2)$.
Thus
\begin{equation}\label{eq:bochner}
 \frac{1}{2}\mathcal{L}_{s_j}(|\nabla q_j|^2)
 =|D^2q_j|^2+2K_j[\nabla q_j,\nabla q_j]-2\nabla q_j\cdot\nabla q .
\end{equation}
Note that $s_{j}^{2}\mathcal{L}_{s_{j}}(|\nabla q_{j}|^{2})=\operatorname{div}(s_{j}^{2}\nabla(|\nabla q_{j}|^{2}))$ in $G_{j}$. Since  $s_{j},q_{j}\in C^{\infty}(\overline{G_{j}})$ and $s_j=0$ on $\partial G_j$, by the divergence theorem, $\int_{G_{j}}s_{j}^{2}\mathcal{L}_{s_{j}}(|\nabla q_{j}|^{2})dx=0$. Moreover, the function
\[
 s_j^2K_j=e^{2q_j}(\nabla p_j\otimes\nabla p_j-p_jD^2p_j)
\]
is in $C^\infty(\overline{G_j})$. Therefore, when we multiply both sides of~\eqref{eq:bochner} by $s_j^2$, both sides are integrable on $G_{j}$, and the integral of the left-hand side over $G_{j}$ vanishes. Combining this result with $K_j\ge\kappa_d I$ and the Cauchy-Schwarz inequality, we see that
\[
 \kappa_d \norm{s_j\nabla q_j}_{L^2(G_j)}^2
 \le\int_{G_j}s_j^2\,\nabla q_j\cdot\nabla q\dd\le \norm{s_j\nabla q_j}_{L^2(G_j)} \norm{s_j\nabla q}_{L^2(G_j)} .
\]
Thus we have $\kappa_d \norm{s_j\nabla q_j}_{L^2(G_j)}\le \norm{s_j\nabla q}_{L^2(G_j)}$ for all $j\ge1$, and this holds in
the case $\norm{s_j\nabla q_j}_{L^2(G_j)}=0$ as well.

Next, we bound $\norm{s_j\nabla q}_{L^2(G_j)}$ in terms of $\norm{s_j\nabla q_j}_{L^2(G_j)}$. We use the test function $s_j^2/p_j=p_j e^{2q_j}\in H_0^1(G_j)$ in the equation $(-\Delta+V_{U})p_{j}=\lambda_{j}p_{j}$; by integrating by parts, we obtain that
\begin{align*}
     \|T_Us_j\|_{L^{2}(G_{j})}^{2}-\lambda_{j}&=Q_{U,j}(s_j)-\lambda_{j}\\&=\int_{G_j}|\nabla s_j-(s_j/p_j)\nabla p_j|^2\dd=\norm{s_j\nabla q_j}_{L^2(G_j)}^2.
\end{align*}
From $s_j\nabla q=T_Us_j-T_\psi s_j$ and $\norm{s_j}_{L^2(G_j)}=1$, it
follows from~\eqref{eq:compact-transform} and Lemma~\ref{lem:exhaustion} (1),
\[
 \norm{s_j\nabla q}_{L^2(G_j)}\le\sqrt{\norm{s_j\nabla q_j}_{L^2(G_j)}^2+\lambda_j}+\sqrt{\nu_j}
     \le \norm{s_j\nabla q_j}_{L^2(G_j)}+\sqrt{\lambda_j}+\sqrt{\nu_j}.
\]
Combining the estimates above, we deduce from
Lemma~\ref{lem:exhaustion} that
\[
 (\kappa_d-1)\norm{s_j\nabla q_j}_{L^2(G_j)}\le\sqrt{\lambda_j}+\sqrt{\nu_j}\longrightarrow0 .
\]
Since $\kappa_d>1$, we have $\norm{s_j\nabla q_j}_{L^2(G_j)}\to0$, and thus $\norm{s_j\nabla q}_{L^2(G_j)}\to 0$ as $j\to\infty$.

Since, $Q_{U,j}(s_j)=\lambda_{j}+\|s_{j}\nabla q_{j}\|_{L^{2}(G_{j})}^{2}\to 0$, by Lemma \ref{lem:exhaustion} (2), $s_{j}\to U/\|U\|_{2}=\phi$ in $L^{2}(\Omega)$ and a.e. up to a subsequence. Hence, by the Fatou's lemma,
\begin{align*}
    \norm{\phi\nabla q}_{L^2(\Omega)}^{2}\leq \liminf_{j\to\infty } \norm{s_{j}\nabla q}_{L^2(G_{j})}^{2}=0.
\end{align*}
Since $U$ is positive and $\Omega$ is connected, $\nabla q=0$ a.e., and thus $q$ is constant. This implies $\psi=cU$ for a constant $c>0$.
Substitution into~\eqref{eq:pde} gives $\log c^2=0$.
Hence $\psi=U$.
\end{proof}
\section{Stability of the positive weak solution: Proof of Theorem~\ref{thm:quant-intro}}\label{sec:stability}
\begin{proof}[Proof of Theorem~\ref{thm:quant-intro}]
It follows from Proposition~\ref{prop:curvature} that~(1) holds, and~(2)
follows from Proposition~\ref{prop:quantitative} since
$F(\phi)=c_\Omega$.

To prove~(3), note that for any function $h\in C_c^\infty(\Omega)$ the
second derivative of $t\mapsto J(U+th)$ at $t=0$ is the quadratic form
$q_+(h)$ in~\eqref{eq:q}. With $E$ defined in terms of $U$,
Proposition~\ref{prop:absorption} implies that for any
$h\in H_0^1(\Omega)$ we have
\[
 q_+(h)=E(h)-2\norm h_2^2,\qquad
 \norm{\nabla h}_2^2-(\log\norm U_\infty^2)\norm h_2^2
 \le E(h)\le C\norm h_{H^1}^2.
\]
Thus, when $M>0$ is sufficiently large, the square root of
$q_+(h)+M\norm h_2^2$ is equivalent to the $H^1(\Omega)$ norm, so that
$q_+$ is closed and bounded from below; by the Rellich--Kondrachov
theorem, the associated self-adjoint operator
$L_+=-\Delta-\log U^2-2$ has compact resolvent.

From the weak form of~\eqref{eq:pde} for $U$, we see that
$q_+(U,h)=-2\langle U,h\rangle$ holds for all $h\in H_0^1(\Omega)$,
where $q_+(\cdot,\cdot)$ is the bilinear form associated with $q_+$, and
hence $L_+U=-2U$.

For any function $h\in H_0^1(\Omega)$ in $U^{\perp}:=\{h\in L^{2}(\Omega):\int Uh dx=0\}$, $\int_{\Omega }g d\mu=0$ for $g=h/\phi$ and $d\mu=\phi^{2}dx$. Hence, by Proposition~\ref{prop:absorption} (3) for $m=\kappa_{d}$, we obtain
\[
 \norm h_2^2=\Var_\mu(h/\phi)
 \le (2\kappa_d)^{-1}E(h)
 =(2\kappa_d)^{-1}(q_+(h)+2\norm h_2^2).
\]
Hence $q_+(h)\ge2(\kappa_d-1)\norm h_2^2$ holds for all
$h\in H_0^1(\Omega)\cap U^\perp$. Note that $L_+$ is self-adjoint with
$L_+U=-2U$, and thus $L_{+}U^{\perp}\subset U^{\perp}$. Hence, -2 is an eigenvalue of multiplicity $1$. Since for every eigenvalue $\mu\not=-2$ of $L_{+}$ has an eigenfunction $h\in U^{\perp}\setminus\{0\}$, this implies that $\mu\geq 2(\kappa_{d}-1)>0$. Thus, $\ker L_{+}=\{0\}$ and $-2$ is the unique negative eigenvalue of $L_{+}$. 
\end{proof}
\section{Symmetry breaking on annuli}\label{sec:annuli}
In Theorem~\ref{thm:annulus}, our assumption $R^2\ge(N-1)/2$ depends
only on the inner radius $R$. In order to prove that symmetry breaking occurs for any
$R'>R$, it is enough to use a test function defined in terms of a spherical harmonic of degree one.

\begin{proof}[Proof of Theorem~\ref{thm:annulus}]
Set $c=c_A$. Since the domain $A$ is connected, we see from
Proposition~\ref{prop:existence} that there exists a minimizer $\phi$ of
$F_A$ in $\{v\in H_0^1(A):\norm v_2=1\}$ such that $\phi>0$ in $A$, and
if we assume by contradiction that $\phi$ is radial, then $\phi$
satisfies~\eqref{eq:EL} for $G=A$.

We take a test function of the form $w_\eps=\phi(1+\eps Y)$, where
$Y(x)=x_1/|x|$ and $|\eps|<1/2$.
Since the functions $1+\eps Y$ and $(1+\eps Y)^2$ and the first
derivatives of these functions are bounded in $A$, both $w_\eps$ and
$\phi(1+\eps Y)^2$ are in $H_0^1(A)$; using a test function of the form
$\phi(1+\eps Y)^2$ in~\eqref{eq:EL}, we obtain that
\begin{align*}
     F_A(w_\eps)
 =c\norm{w_\eps}_2^2
  +\eps^2\int_A\phi^2|\nabla Y|^2\dd
  -\int_A\phi^2(1+\eps Y)^2\log(1+\eps Y)^2\dd,
\end{align*}
and the last integral on the right-hand side is finite since
$1/2\le1+\eps Y\le3/2$ in $A$. Radial symmetry of $\phi$ implies
that $\int_A\phi^2Y\dd=0$ and
$\norm{w_\eps}_2^2=1+\eps^2\int_A\phi^2Y^2\dd$. Applying
Lemma~\ref{lem:functionals}(3) for $t=\norm{w_\eps}_2^{-1}$, we deduce that
\begin{equation}\label{eq:normalization}
F_A(w_{\eps}/\|w_{\eps}\|_2)=\frac{F_A(w_{\eps})}{\|w_{\eps}\|_2^{2}}+\log\|w_{\eps}\|_2^{2}.
\end{equation}
Taylor's formula gives
$(1+z)^2\log(1+z)^2=2z+3z^2+O(|z|^3)$ as $z\to0$, and since
$\log\norm{w_\eps}_2^2=\eps^2\int_A\phi^2Y^2\dd+O(\eps^4)$, we deduce
from~\eqref{eq:normalization} that
\begin{equation}\label{eq:annular-variation}
 F_A(w_\eps/\norm{w_\eps}_2)-c
 =\eps^2\Bigl(\int_A\phi^2|\nabla Y|^2\dd
                    -2\int_A\phi^2Y^2\dd\Bigr)+O(|\eps|^3).
\end{equation}
In polar coordinates $x=r\theta$ with $r=|x|\in(R,R')$ and
$\theta\in\Sph^{N-1}$, we write $Y(r\theta)=Y_1(\theta)=\theta_1$.
Since we have $|\nabla Y(r\theta)|^2=r^{-2}|\nabla_{\Sph^{N-1}}Y_1(\theta)|^2$
and $-\Delta_{\Sph^{N-1}}Y_1=(N-1)Y_1$, the coefficient of $\eps^2$ on
the right-hand side of~\eqref{eq:annular-variation} is equal to
\[
 \int_{\mathbb{S}^{N-1}}Y_1^{2}d\sigma\int_R^{R'}\phi(r)^2r^{N-1}
 \Bigl(\frac{N-1}{r^2}-2\Bigr)\,dr.
\]
For all $r\in(R,R')$ we have $(N-1)/r^2<(N-1)/R^2\le2$, and hence the
value of this integral is negative for all $R'>R$, and this holds for
$R^2=(N-1)/2$ as well. For sufficiently small $\eps\ne0$, this
contradicts the minimality of $\phi$. Therefore, all
minimizers $\phi$ of $F_A$ in $\{v\in H_0^1(A):\norm v_2=1\}$ such that
$\phi>0$ in $A$ are nonradial.

Finally, for all $g\in SO(N)$, $F_{A}(v(x))=F_{A}(v(gx))$. Hence, if positive minimizer is unique, then it is radially symmetric, which contradicts to the symmetry breaking of minimizers. Hence, positive minimizers are not unique, and thus by Proposition \ref{prop:existence}, positive least energy solutions are not unique. This completes the proof.
\end{proof}

\appendix

\section{Proofs of Lemmas~\ref{lem:oscillator}--\ref{lem:functionals}}

\subsection{Proof of Lemma~\ref{lem:oscillator}}\label{Pflem:oscillator}
\begin{proof}
Set $I_d=(-d/2,d/2)$. Recall the characterization of the first eigenvalue
on $I_d$:
\[
 \Lambda_d(b)=\inf\Bigl\{\int_{I_d}|u'|^2\dd+b\int_{I_d}x^2u^2\dd:
 u\in H_0^1(I_d),\ \norm{u}_{L^2(I_d)}=1\Bigr\}.
\]
For any $0<b_1<b_2$, if $u\in H_0^1(I_d)$ is the first eigenfunction for $b_1$
with $\norm{u}_{L^2(I_d)}=1$, then we have monotonicity result
\[
 \frac{\Lambda_d(b_2)}{b_2}
 \le\frac{\int|u'|^2\dd}{b_2}+\int x^2u^2\dd
 <\frac{\int|u'|^2\dd}{b_1}+\int x^2u^2\dd
 =\frac{\Lambda_d(b_1)}{b_1}.
\]
From $\Lambda_d(b)\ge\Lambda_d(0)=\pi^2/d^2$ we see that
$\Lambda_d(b)/b\to\infty$ as $b\to0^+$, and if we take a smooth cut-off
function $\eta\in C_c^\infty((-1,1))$ with $\eta\not\equiv0$ and use a
test function of the form $\eta(b^{1/4}x)$ for sufficiently large $b>0$,
then we get $\Lambda_d(b)\le C\sqrt b$ and hence $\Lambda_d(b)/b\to0$
as $b\to\infty$.

The fact $\kappa_d>1$ follows next. For all $u\in H_0^1(I_d)$ and $b>0$ we
have
\[
 \int|u'|^2\dd+b\int x^2u^2\dd
 =\sqrt b\int u^2\dd+\int|u'+\sqrt b\,xu|^2\dd.
\]
If the first eigenfunction $u\in H_0^1(I_d)$ satisfies
$\Lambda_d(b)=\sqrt b$, then we see that $u'+\sqrt b\,xu=0$ in $I_d$,
which contradicts that $u(\pm d/2)=0$, so that $\Lambda_d(b)>\sqrt b$
for all $b>0$ and in particular $\Lambda_d(1)>1$; since
$\Lambda_d(b)/b$ is continuous and strictly decreasing on $(0,\infty)$,
there exists a unique constant $\kappa_d>1$ such that
$\Lambda_d(\kappa_d)=\kappa_d$, which proves~\eqref{eq:root-sign} for
all $a>0$, and when $a=0$, both $a\ge\Lambda_d(a)$ and $a\ge\kappa_d$ are
false because of $\Lambda_d(0)>0$ and $\kappa_d>1$.

Moreover, we show that $\kappa_{d}-1=O(e^{-cd^{2}})$ for some $c>0$. Note that for $d'>d$, $H^{1}_{0}(I_{d})\subset H^{1}_{0}(I_{d'})$, and thus $\Lambda_{d'}(b)\leq \Lambda_{d}(b)$. Then, for $b=\kappa_{d'}$, $1=\Lambda_{d'}(b)/b\leq \Lambda_{d}(b)/b$. Hence, $\kappa_{d'}\leq \kappa_{d}$, and thus $\kappa_{d}$ is non-increasing with respect to $d>0$. Therefore, $\kappa_{d}\to \kappa$ for some $\kappa\geq 1$ as $d \to \infty$. 

To estimate $\Lambda_{d}(\kappa_{d})$, we put $u_{d}(x)=\eta(x/d)\exp(-\sqrt{\kappa_{d}}x^{2}/2)$, where $\eta\in C^{\infty}_{c}(-1/2,1/2)$ satisfies $0\leq \eta \leq 1$ with $\eta\equiv 1$ on $(-1/4,1/4)$. Then $u_{d}\in H^{1}_{0}(I_{d})$ with
\begin{align*}
    u_{d}'(x)=d^{-1}\eta'(x/d)\exp(-\sqrt{\kappa_{d}}x^{2}/2)-\sqrt{\kappa_{d}}xu_{d}.
\end{align*}
Since $|\eta'(x/d)|\leq \|\eta'\|_{L^{\infty}(\R)}1_{\{x\in\R:d/4\leq |x|\leq d/2\}}$ and $\kappa_{d}\to \kappa$ for some $\kappa\geq 1$, we conclude that
\begin{align*}
\Lambda_{d}(\kappa_{d})\leq \frac{\int_{I_{d}}|u_{d}'|^{2}+\kappa_{d}x^{2}u_{d}^{2}dx}{\int_{I_{d}}u_{d}^{2}dx}&=2\kappa_{d}\frac{\int_{I_{d}}x^{2}u_{d}^{2}dx}{\int_{I_{d}}u_{d}^{2}dx}+O(de^{-\sqrt{\kappa_{d}}d^{2}/16})\\&=\sqrt{\kappa_{d}}+O(e^{-cd^{2}})
\end{align*}
as $d\to \infty$ for some $c>0$ independent of $d$. This implies that $\kappa_{d}\leq \sqrt{\kappa_{d}}+O(e^{-cd^{2}})$, and thus $1<\sqrt{\kappa_{d}}\leq 1+O(e^{-cd^{2}})$. This proves $\kappa_{d}=1+O(e^{-cd^{2}})$.
\end{proof}

\subsection{Proof of Lemma~\ref{lem:regularity}}\label{Pflem:regularity}
\begin{proof}
First, we prove the regularity of any weak solution $u$ in $G$. When
$N\ge3$, set $\sigma=(N-1)/(N-2)$ and $r_0=2N/(N-2)$: from
$u\in L^{r_0}_{\rm loc}(G)$ and $|t\log t^2|\le C(1+|t|^\sigma)$, by
using standard elliptic estimates on balls in $G$ we see that
$u\in L^{r_{j+1}}_{\rm loc}(G)$, where
\begin{equation*}
 \frac1{r_{j+1}}=\frac\sigma{r_j}-\frac2N
 \qquad\text{as long as }r_j/\sigma<N/2.
\end{equation*}
From $(\sigma-1)/r_j\le(\sigma-1)/r_0=1/(2N)$ we have
$1/r_j-1/r_{j+1}\ge 3/(2N)$, so that after a finite number of steps we
obtain $r_j/\sigma\ge N/2$, and by the Sobolev embedding we see that
$u\in L^p_{\rm loc}(G)$ for all $p\in(1,\infty)$; when $N=2$, this
follows from the Sobolev embedding on $H^1_{\rm loc}(G)$. Thus for all
$N\ge2$, we have $u\log u^2\in L^p_{\rm loc}(G)$ for all
$p\in(1,\infty)$, and from standard elliptic estimates we obtain that
$u\in W^{2,p}_{\rm loc}(G)$ for all $p\in(1,\infty)$, which implies that
$u\in C^{1,\alpha}_{\rm loc}(G)$ for all $\alpha\in(0,1)$.

Now suppose that $u\ge0$ and $u\not\equiv0$ in $G$. Define $\beta(s)=0$
for $s\le0$, $\beta(s)=-s\log s^2$ for $0<s\le e^{-1}$ and
$\beta(s)=2/e$ for $s>e^{-1}$, so that $\beta$ is a continuous monotone
increasing function on $\R$. Since $-s\log s^2\le2/e$ for all $s>0$, we
see that $\Delta u\le\beta(u)$ in $G$, and for $0<s\le e^{-1}$ we have
$j(s)=\int_0^s\beta(t)\,dt\le s\beta(s)$ and hence
\[
 \int_0^{e^{-1}}\frac{ds}{\sqrt{j(s)}}
 \ge\int_0^{e^{-1}}\frac{ds}{s\sqrt{\log(1/s^2)}}
 =\int_2^\infty\frac{dt}{2\sqrt t}=\infty.
\]
Since $u\in L^1_{\rm loc}(G)$ and $\Delta u\in L^1_{\rm loc}(G)$, $u>0$ in $G$
follows from the strong maximum principle in~\cite{Vazquez1984}. Moreover, since $t\log t^2$ is smooth on $(0,\infty)$, standard elliptic estimates \cite{GT} give $u\in C^{\infty}(G)$.  
\end{proof}

\subsection{Proof of Lemma~\ref{lem:groundstate}}\label{Pflem:groundstate}
\begin{proof}
Let $w\in H^{1}_{0}(\Omega)$ be a positive weak solution of \eqref{eq:pde}. Then by Lemma~\ref{lem:regularity}, $w$ is a positive smooth function on
$\overline D\subset \Omega$. Since $h^2/w\in H^{1}_{0}(D)  \;(\subset H^{1}_{0}(\Omega)$ by the zero extension) for any $h\in C_c^\infty(D)$, by \eqref{eq:weakpde} for $u=w$ and $\xi=h^{2}/w$, we have
\[
 \int_D \left(2h\nabla h\cdot\nabla\log w-h^2|\nabla\log w|^2\right)\dd
 =\int_D h^2\log w^2\dd.
\]
Hence, from the definition of $|\nabla h-h\nabla\log w|^2$, we
obtain~\eqref{eq:compact-transform} for all $h\in C_c^\infty(D)$. Since $\log w\in C^{\infty}(\overline{D})$,
both sides of~\eqref{eq:compact-transform} are continuous in
$h\in H_0^1(D)$, and by the density argument, \eqref{eq:compact-transform} holds for all $h\in H^{1}_{0}(D)$.
Moreover, when $w$ is log-concave on a bounded domain $\Omega$ that is
convex, $-\log w$ is convex on $\Omega$ and hence for a fixed
$x_0\in\Omega$ its graph lies above the tangent plane at $x_0$, that is,
$\log w(x)\le\log w(x_0)+\nabla\log w(x_0)\cdot(x-x_0)$ for all
$x\in\Omega$, which shows that $w$ is bounded from above on $\Omega$
and $V_w=-\log w^2$ is bounded from below on $\Omega$.
\end{proof}

\subsection{Proof of Lemma~\ref{lem:exhaustion}}\label{Pflem:exhaustion}
\begin{proof}
By a translation we can assume that $0\in\Omega$. Define
$\gamma(x)=\inf\{t>0:x\in t\Omega\}$ for $x\in\R^N$: since $\Omega$ is
a bounded domain in $\R^N$ that is convex with $0\in\Omega$, the
function $\gamma$ is finite and convex on $\R^N$, so that $\gamma$ is
continuous in $\R^N$ and $\Omega=\{x\in\R^N:\gamma(x)<1\}$. Choose a
radially symmetric function $\theta\in C_c^\infty(\R^N)$ with
$\theta\ge0$ and $\int_{\R^N}\theta\dd=1$, set
$\theta_\eps(x)=\eps^{-N}\theta(x/\eps)$ for $\eps>0$, and define
$f_\eps(x)=(\gamma*\theta_\eps)(x)+\eps|x|^2$; since $\gamma$ is convex
and $\theta_\eps(-y)=\theta_\eps(y)$, we have
$\tfrac12(\gamma(x-y)+\gamma(x+y))\ge\gamma(x)$ and hence
$f_\eps\ge\gamma$ in $\R^N$, and we also see that $f_\eps$ is a smooth
function with $D^2f_\eps\ge2\eps I$ in $\R^N$ such that
$f_\eps\to\gamma$ uniformly on any compact subset of $\R^N$ as
$\eps\to0^+$.

Set $G_0=\varnothing$. For each $j\ge1$, define the compact set
\[
 K_j=\overline{G_{j-1}}\cup\{\gamma\le1-1/(j+1)\}\subset\Omega,
\]
and choose $t_j\in(\max_{K_j}\gamma,1)$ and $\eps_j\in(0,1/j)$ such that
$\max_{K_j}f_{\eps_j}<t_j$, which gives
\[
 K_j\subset G_j:=\{f_{\eps_j}<t_j\}\subset\{\gamma<t_j\}\Subset\Omega.
\]
Since $t_j>\min_{\R^N}f_{\eps_j}$ and $D^2f_{\eps_j}\ge2\eps_j I$ in
$\R^N$, we see that $t_j$ is a regular value of $f_{\eps_j}$ and that
$\partial G_j$ is smooth and uniformly convex, with $G_j\Subset G_{j+1}$
and $\bigcup_jG_j=\Omega$.

Let $w$ be a weak solution with $w>0$ in $\Omega$. We see
from~\eqref{eq:compact-transform} that $\lambda_{w,j}\ge0$, and since
$G_j\subset G_{j+1}$ the sequence $\lambda_{w,j}$ is monotone
decreasing in $j$. Choose a sequence $v_k\in C_c^\infty(\Omega)$ such
that $v_k\to w$ in $H_0^1(\Omega)$ and $v_k(x)\to w(x)$ for a.e.\
$x\in\Omega$, so that $h_k=\min(w,v_k^+)$ has compact support in
$\Omega$ with $h_k\to w$ in $H_0^1(\Omega)$ and $h_k(x)\to w(x)$ for
a.e.\ $x\in\Omega$. By the Sobolev embedding we have
$|V_w|h_k^2\le w^2|\log w^2|\in L^1(\Omega)$, and by the dominated
convergence theorem together with the equation for $w$ with the test
function $w$ we see that
\[
 \int_\Omega (|\nabla h_k|^2+V_wh_k^2)\,dx\longrightarrow0 .
\]
For each fixed $k$ with $h_k\not\equiv0$, we have
$\operatorname{supp}h_k\subset G_j$ for all sufficiently large $j$, so
that we can use $h_k$ in the characterization of $\lambda_{w,j}$ and
then let $k\to\infty$ to obtain $\lim_{j\to\infty}\lambda_{w,j}=0$.

Next, for the convergence of $r_j$, Lemma~\ref{lem:groundstate} shows
that $V_U$ is bounded from below on $\Omega$. Thus the function $r_j$
extended by zero on $\Omega\setminus G_j$ is bounded in $H_0^1(\Omega)$,
and for any subsequence of $r_j$, if we take a subsequence if necessary,
by the Rellich--Kondrachov theorem we can assume that it converges
weakly in $H_0^1(\Omega)$ and strongly in $L^2(\Omega)$ to some function
$r\in H_0^1(\Omega)$ with $r\ge0$ and $\norm r_2=1$; since $T_Ur_j\to0$
in $L^2$ on any compact subset of $\Omega$
by~\eqref{eq:compact-transform}, we obtain $\nabla(r/U)=0$ in the sense
of distributions in $\Omega$, so that $r=\phi$ since $\Omega$ is
connected, and hence the whole sequence $r_j$ converges to $\phi$ in
$L^2(\Omega)$.

Since $U\in C^{\infty}(\Omega)$ by Lemma \ref{lem:regularity}, for the first eigenfunctions $p_j$, on any compact subset of $\Omega$, 
the coefficients of $-\Delta p_j=(\lambda_{U,j}-V_U)p_j$ are smooth and
their derivatives of all orders are uniformly bounded. From elliptic
estimates~\cite{GT} and $p_j\to\phi$ in $L^2(\Omega)$, we conclude that
$p_j\to\phi$ in $C^2_{\rm loc}(\Omega)$.
\end{proof}

\subsection{Proof of Lemma~\ref{lem:functionals}}\label{Pflem:functionals}
\begin{proof}
To prove~(1), it suffices to argue the continuity and $C^{1}$ property of $v\mapsto \int_G v^{2}\log v^{2}\dd$. We first show that $v\mapsto \int_G v^{2}\log v^{2}\dd$ is $C^{1}$ on $H^{1}_{0}(G)$.  Put
$g(t)=t^2\log t^2$ for $t\ne0$ and $g(0)=0$. Then
$g'(t)=2t(\log t^2+1)$ for $t\ne0$ with $g'(0)=0$ is a continuous
function on $\R$. We fix $p>1$ and $q>2$ such that $pq<2N/(N-2)$ when
$N\ge3$ (with any $p>1$ and $q>2$ when $N=2$), and for a fixed
$v\in H_0^1(G)$, set
\[
 D_w=\sup_{0\le t\le1}|g'(v+tw)-g'(v)|.
\]
Note that for $p>1$, there exists a constant $C_{p}>0$ such that  $|g'(s)|\le C_p(1+|s|^p)$ for all $s\in \R$. Hence, by the Sobolev embedding, we see
that $g'(v)\in L^q(G)$ and $\norm{D_w}_q\le C(v)$ whenever
$\norm w_{H^1}\le1$.

We show that $\norm{D_w}_2\to0$ as $\norm w_{H^1}\to0$. When
$\norm w_{H^1}\le1$, for any measurable subset $S$ of $G$, H\"older's inequality gives
\begin{align*}
    \norm{D_w}_{L^2(S)}\le\norm{D_w}_q|S|^{1/2-1/q}\le C(v)|S|^{1/2-1/q}.
\end{align*}
For any $\eps>0$, we choose $R>1$ sufficiently large so that
$C(v)|\{|v|>R\}|^{1/2-1/q}<\eps$ for all $w$ with $\norm w_{H^1}\le1$. Moreover, on $S_w=\{|w|>\norm w_2^{1/2}\}$, we have $|S_w|\le\norm w_2$ for $w\not\equiv0$, and hence $\norm{D_w}_{L^2(S_w)}\to0$ as $\norm w_{H^1}\to0$. Since $|w|\leq \|w\|_{2}^{1/2}\leq 1$ on $\{|v|\leq R\}\setminus S_{w}$ and $g'$
is uniformly continuous on $[-R-1,R+1]$, on
$\{|v|\le R\}\setminus S_w$, we see that $D_w\to0$ uniformly. Combining these facts, we conclude that $\norm{D_w}_2\to0$ as
$\norm w_{H^1}\to0$.

With $t=1$ in the definition of $D_w$, we see that $v\mapsto g'(v)$ is
continuous from $H_0^1(G)$ to $L^2(G)$. Moreover, by the fundamental
theorem of calculus we obtain that
\begin{align*}
    \left|\int_G\bigl(g(v+w)-g(v)-wg'(v)\bigr)\dd\right|&=\left|\int_Gw\int_{0}^{1}\bigl(g'(v+tw)-g'(v)\bigr)dt\dd\right|\\&\leq \left|\int_{G}|w|D_{w}dx\right|
 \le\norm w_2\norm{D_w}_2=o(\norm w_{H^1}),
\end{align*}
which shows that $v\mapsto\int_Gg(v)\dd$ belongs to $C^1(H_0^1(G),\R)$ with the Fr\'echet derivative $w\mapsto \int_{G}g'(v)wdx$ 
(that is, it is continuously Fr\'echet differentiable on $H_0^1(G)$). Next, we prove that $v\mapsto \int_{G}g(v)dx$ is continuous on $L^{s}(G)$ for all $2<s<\infty$.
If $v_n\to v$ in $L^s(G)$ for some $s\in(2,\infty)$, then $g(v_n)\to g(v)$ in measure on $G$ and for a
fixed $r\in(2,s)$ the bound $|g(t)|\le C_r(1+|t|^r)$ gives the uniform
integrability of $\{g(v_n)\}$ on $G$, so that $g(v_n)\to g(v)$ in
$L^1(G)$. This proves (1).

For~(2), we see from~(1) that the derivative of $J_G$ at $v\in H_0^1(G)$
is given by $J_G'(v)=-\Delta v-v\log v^2$ in $H^{-1}(G)$, so that
$J_G'(v)=0$ if and only if $v$ is a weak solution, and
$\langle J_G'(v),v\rangle=F_G(v)$ holds for all $v\in H_0^1(G)$.

For~(3), we have $\log(t^2v^2)=\log t^2+\log v^2$ where $v\ne0$, with
the products with $v^2$ equal to zero where $v=0$. For~(4), if we take
$\norm v_2=1$ in~(3) and use $2J_G(tv)=F_G(tv)+t^2$, then we see that
$F_G(tv)=0$ if and only if $\log t^2=F_G(v)$, and for any $w\in H_0^1(G)$
with $w\ne0$ and $F_G(w)=0$, we set $v=w/\norm w_2$ and $t=\norm w_2$ to
obtain~\eqref{eq:Nehari}.
\end{proof}

\section*{Acknowledgments}
E. Jeon was supported by the National Research Foundation of Korea (NRF) grant
funded by the Korea government (MSIT) (No. RS-2023-00213407). J. Seo was supported by Global - Learning \& Academic research institution for Master's$\cdot$PhD students, and Postdocs (LAMP) Program of the National Research Foundation of Korea (NRF) grant funded by the Ministry of Education (RS-2025-25440216). 

\subsection*{Declaration}
The authors have no conflict of interest.

The authors used  Claude Fable 5.1 for language editing and cross-checking computations. After using this tool, the authors reviewed and edited the content as needed, and take full responsibility for the content of the publication.

\end{document}